\documentclass[11pt,a4paper]{article}
\usepackage[margin=28mm]{geometry}
\usepackage{amsmath,amssymb,amsthm,booktabs,array}
\usepackage[T1]{fontenc}
\usepackage{lmodern}
\usepackage[colorlinks=true,linkcolor=black,citecolor=blue,urlcolor=blue]{hyperref}
\numberwithin{equation}{section}
\newtheorem{theorem}{Theorem}[section]
\newtheorem{proposition}[theorem]{Proposition}
\newtheorem{lemma}[theorem]{Lemma}
\newtheorem{corollary}[theorem]{Corollary}
\theoremstyle{remark}\newtheorem{remark}[theorem]{Remark}
\newcommand{\res}{\mathop{\mathrm{Wres}}}
\newcommand{\rr}{\mathcal R}
\newcommand{\tr}{\mathop{\mathrm{tr}}}
\newcommand{\Ric}{\mathop{\mathrm{Ric}}}
\newcommand{\dv}{\,d\mathrm{vol}_g}
\newcommand{\Id}{\mathrm{Id}}
\title{Quartic Galileon Functionals for Spectral Triples}
\author{Yong Wang\\
\normalsize School of Mathematics and Statistics,\\
\normalsize Northeast Normal University,\\
\normalsize Changchun Jilin, 130024, China\\
\normalsize E-mail: \href{mailto:wangy581@nenu.edu.cn}{wangy581@nenu.edu.cn}}\date{}

\newcommand{\R}{\mathcal R}
\newcommand{\Res}{\operatorname{Wres}}
\newcommand{\av}[1]{\langle #1\rangle}
\begin{document}\maketitle
\begin{abstract}
We develop an ordered residue construction of scalar derivative actions on even-dimensional Riemannian manifolds and on suitable spectral triples. Short words in $[D,\phi]$ and $[D^2,\phi]$ recover polynomial kinetic terms, a cubic Galileon, and the established Einstein-tensor derivative coupling. A four-word insertion reduces from differential order two to order one, yielding a quartic Galileon expression with an explicit Ricci correction. We identify its difference from the covariant quartic Galileon and give the missing curvature completion. The completed functional admits a finite formula for arbitrary smooth self-adjoint endomorphism perturbations of the spin Dirac operator. We evaluate Clifford one-form and three-form perturbations, the full de Rham operator, a twisted spin Dirac operator, an equal-scalar two-sheet model, and the standard flat noncommutative torus. For a specified product of boundary truncations on a warped collar, we compute the additional residue as a closed geometric expression involving the scalar gradient, Hessian, and mean curvature. The six-dimensional expression simplifies substantially. Normalizations, ordering choices, analytic hypotheses, and the distinction between spectral boundary residues and variational boundary counterterms are made explicit.
\end{abstract}
\tableofcontents
\clearpage
\section{Introduction}
Spectral geometry associates local geometric quantities with asymptotic properties of elliptic operators. For a Dirac operator, inverse-power residues and heat coefficients provide particularly economical descriptions of volume and curvature. The gravitational residue identities of Kastler and Kalau--Walze, and their heat-coefficient interpretation, are foundational examples \cite{Kastler,KalauWalze,Ackermann}. Differential insertions enrich this correspondence: instead of a scalar invariant alone, one can recover metric and curvature tensors through multilinear spectral functionals. The spectral metric and Einstein constructions of D\k{a}browski, Sitarz and Zalecki \cite{DSZ}, their Hodge--Dirac counterparts \cite{Hodge}, and subsequent perturbation formulas \cite{BDSZ} provide the immediate geometric background for the present work. Heat-kernel methods supply a complementary local calculus and fix the normalization of the relevant coefficients \cite{Vassilevich}.

Scalar derivative theories pose a related, but distinct, problem. A generic action containing second derivatives of a scalar produces higher-order field equations. Galileon interactions select combinations in which the unwanted derivatives cancel. The flat-space construction of Nicolis, Rattazzi and Trincherini \cite{NRT} and its covariant completion by Deffayet, Esposito-Far\`ese and Vikman \cite{DEV} show that curvature terms are essential when the metric is dynamical. Generalized Galileons and their relation to second-order scalar--tensor theory have since been developed systematically \cite{Generalized,Kobayashi}. Their appearance through dimensional reduction of Lovelock actions \cite{Lovelock} further illustrates that the same scalar interactions can admit different geometric origins. Our question is whether a short, explicitly ordered operator expression can encode these scalar combinations, and how that encoding changes when the operator or its geometry changes.

We start with the four-term residue expression appearing in the study of the Connes--Chamseddine cycle by Wu and Wang \cite{WW}, and specialize all four nonconstant inputs to one real function $\phi$. Let $A=[D,\phi]$ and $B=[D^2,\phi]$. This specialization is restrictive enough to imply $A^2=-|\nabla\phi|^2\Id$, yet retains a nontrivial distinction among differently ordered products of $A$ and $B$. The main algebraic observation is that the particular combination $B^2A^2-AB^2A+A^2B^2-BA^2B$ has differential order at most one. Consequently its residue can be computed before undertaking the separate second-order symbol expansions of the four terms. On a closed manifold, the result is the quartic flat Galileon density together with a Ricci-tensor correction. This correction is not the scalar-curvature term required by the covariant Galileon.

The first part of the paper makes this difference exact. It gives the order-reduction proof, derives the necessary integration-by-parts identities, and constructs a residue completion with the correct scalar-curvature coefficient. It also treats shorter words: even powers of $A$ yield polynomial kinetic actions, $A^2B$ yields the cubic Galileon, and $ABD^{-n+1}$ realizes the already established spectral Einstein functional evaluated on $d\phi$. We separate this last application from the reductions proved here. A flat coefficient map shows precisely which integrated Hessian expressions can be selected by changing the four coefficients; arbitrary coefficients do not automatically preserve the cyclic properties of the motivating expression.

The second part asks what the completed construction means beyond the untwisted spin manifold. For a regular spectral triple with an appropriate meromorphic residue trace, we define one ordered extension using $Z=-[\mathcal D,a]^2$. In a noncommutative algebra $Z$ need not be central, so the ordering is genuine mathematical data. We do not claim uniqueness among extensions with the same classical limit. For ordinary scalars on a spin manifold, a finite perturbation formula reduces the calculation for $D+\psi$ to the effective connection, its curvature, and the Weitzenbock potential. It yields an unchanged action for an imaginary Clifford one-form, explicit quadratic couplings for a real three-form, and a quartic-gradient correction in the equal-scalar two-sheet model. The normalized de Rham and twisted-spin answers coincide with the ordinary covariant quartic Galileon. On the standard flat noncommutative torus the answer instead takes the form of a finite ordered differential polynomial.

The third part concerns the boundary. The residue extension of Fedosov, Golse, Leichtnam and Schrohe \cite{FGLS} assigns a trace to operators in Boutet de Monvel's calculus, but a closed operator expression does not determine how its factors are truncated. Pure truncation and a product of truncations have the same interior symbol and can differ by a singular Green contribution. We retain a fixed factorization and evaluate this difference on the warped collars specified in Section~\ref{boundarysection}. The calculation reduces the quartic insertion to two elementary boundary kernels from that framework and then specializes them to a gradient. The result has no remaining contour integrals, Clifford traces, or symbol sums. In dimension six the sphere-volume normalization is one and an additional derivative coefficient vanishes, giving a compact geometric expression. These spectral boundary terms are not identified with the counterterms that make the Horndeski variational problem well posed; the latter problem has its own analysis \cite{Padilla}.

The scope of the assertions is deliberately precise. The analytic construction is Riemannian and elliptic; Lorentzian interpretations compare local covariant densities rather than define a hyperbolic Wodzicki residue. The boundary theorem concerns the unperturbed spin or full de Rham operator and the specified warped collar, not arbitrary endomorphism perturbations at an arbitrary boundary. The finite-model calculations use the same ordinary scalar on both sheets. The paper establishes explicit identities under these hypotheses without claiming that every spectral triple admits a canonical Galileon or that residue representability by itself implies dynamical stability.

The exposition proceeds from the closed spin calculation to its curvature completion, then to admissible spectral triples and perturbations, and finally to the boundary theorem. This organization keeps the basic scalar mechanism separate from the additional analytic choices needed in noncommutative and boundary settings.
\section{Geometric setting and normalization}
Let $(M,g)$ be a closed oriented Riemannian spin manifold of dimension $n=2m\geq2$. Let $S$ be its full complex spinor bundle, of rank $r=2^m$, and let
\begin{equation}
 D=c(e^a)\nabla^S_{e_a},\qquad
 c(\alpha)c(\beta)+c(\beta)c(\alpha)=-2g^{-1}(\alpha,\beta)\Id.
\end{equation}
Thus $D^2=\nabla^{S*}\nabla^S+R/4$. Inverse powers denote parametrices, or spectral inverses set to zero on the kernel. These choices differ only by smoothing operators and give identical residues. We use the residue convention without the factor $(2\pi)^{-n}$ and set
\begin{equation}
 C_n=r\operatorname{vol}(S^{n-1}),\qquad \rr(T)=C_n^{-1}\res(T).
\end{equation}
For the convention including $(2\pi)^{-n}$, replace $C_n$ by $(2\pi)^{-n}C_n$ throughout; all normalized formulas remain unchanged.

Fix $\phi\in C^\infty(M,\mathrm R)$ and write
\begin{equation}
 v=\nabla\phi,\quad s=|v|^2,\quad H=\nabla^2\phi,\quad L=\Delta\phi=\nabla^a\nabla_a\phi,
 \quad A=[D,\phi],\quad B=[D^2,\phi].
\end{equation}
Our curvature convention is characterized by
\begin{equation}\label{divh}
 \nabla^a H_{ab}=\nabla_b L+\Ric_{bc}v^c.
\end{equation}

Our convention is $R(X,Y)Z=\nabla_X\nabla_YZ-\nabla_Y\nabla_XZ-\nabla_{[X,Y]}Z$ and $\Ric(Y,Z)=\sum_a g(R(e_a,Y)Z,e_a)$. Since
\[
 H(X,Y)=X(Y\phi)-(\nabla_XY)\phi=g(\nabla_Xv,Y),
\]
the endomorphism $H^\sharp$, defined by $g(H^\sharp X,Y)=H(X,Y)$, satisfies $H^\sharp X=\nabla_Xv$. In particular $\nabla_{e_a}v=\sum_bH(e_a,e_b)e_b$ in an orthonormal frame; no parallel-frame hypothesis is needed for this expansion. Write $(\nabla H)(X,Y,Z)=(\nabla_XH)(Y,Z)$. Torsion freeness gives
\[
 (\nabla_XH)(Y,Z)-(\nabla_YH)(X,Z)=g(R(X,Y)v,Z).
\]
Using symmetry in the last two slots and tracing yields
\[
 \sum_a(\nabla H)(e_a,e_a,X)
 =\sum_a(\nabla_XH)(e_a,e_a)+\sum_ag(R(e_a,X)v,e_a)
 =X(L)+\Ric(v,X).
\]
Here differentiation commutes with contraction because $\nabla g=0$. This proves \eqref{divh} globally, without integration by parts. In components the equivalent calculation uses $[\nabla_c,\nabla_b]\omega_a=-R_{cba}{}^d\omega_d$ for $\omega=d\phi$.

The basic identities are
\begin{equation}\label{basic}
 A=c(d\phi),\quad A^2=-s\Id,\quad B=-L-2\nabla^S_v,\quad \{D,A\}=B.
\end{equation}
For a spinor$\chi$, the product rule gives $D(\phi\chi)-\phi D\chi=c(d\phi)\chi$ and
\[
 \nabla^{S*}\nabla^S(\phi\chi)-\phi\nabla^{S*}\nabla^S\chi
 =-L\chi-2\nabla_v^S\chi.
\]
The scalar potential $R/4$ commutes with $\phi$, proving \eqref{basic}; expanding $D[D,\phi]+[D,\phi]D$ proves the anticommutator identity. Notice that $[D,\phi^2]=2\phi A$, which must not be confused with $B$.

\begin{lemma}\label{first}
If $P=K^a\nabla^S_{e_a}+F$ is a first-order differential operator with endomorphism coefficients, then
\begin{equation}
 \rr(PD^{-n})=\int_M r^{-1}\tr(F)\dv.
\end{equation}
In particular, $\rr(FD^{-n})=\int_M r^{-1}\tr(F)\dv$ and $\rr(ED^{-n+1})=0$ for every endomorphism $E$.
\end{lemma}
\begin{proof}
At a chosen point use geodesic normal coordinates and a synchronous spin frame. The leading symbol of $D^{-n}$ is $|\xi|^{-n}\Id$, its next symbol vanishes at that point, and the first base derivative of its leading symbol also vanishes. write $p=p_1+p_0$ and $q=\sigma(D^{-n})$. The only terms of degree $-n$ are
\[
 p_0q_{-n}+p_1q_{-n-1}+\frac1i\partial_{\xi_j}p_1\partial_{x^j}q_{-n}.
\]
At the normal-frame center $p_0=F$, $q_{-n}=|\xi|^{-n}\Id$, $q_{-n-1}=0$, and $\partial_xq_{-n}=0$. The last two vanish by the parametrix recursion for $D^2$, whose first-order symbol and the first base derivative of its principal symbol vanish there. This argument applies to first-order insertions; second-order insertions require additional symbol terms. The term $F$ is the covariant zero-order coefficient, not an arbitrary coordinate zero-order coefficient.
Thus the degree $-n$ part of the product is $F|\xi|^{-n}$. Angular integration proves the formula. For the last assertion write $ED^{-n+1}=ED D^{-n}$; the operator $ED=Ec(e^a)\nabla^S_{e_a}$ has no covariant zero-order term. These are pointwise arguments, so the resulting density is global.
\end{proof}

\section{Short words and scalar actions}
\begin{proposition}[Polynomial kinetic terms]
For $k\geq0$ and any smooth function $f$ of one real variable,
\begin{equation}\label{kinetic}
 \rr(f(\phi)A^{2k}D^{-n})=(-1)^k\int_M f(\phi)s^k\dv.
\end{equation}
\end{proposition}
\begin{proof}
The insertion equals $(-1)^kf(\phi)s^k\Id$. Apply Lemma~\ref{first}.
\end{proof}
Thus a polynomial in the scalar kinetic invariant, with field-dependent coefficients, has an immediate residue representation. In particular $-\rr(A^2D^{-n})$ is the Dirichlet energy, whereas $\rr(A^4D^{-n})$ is its quartic-gradient analogue. A potential is represented by $\rr(V(\phi)D^{-n})$. Replacing $A$ by $[D,\phi^2]$ yields $-4\int\phi^2s\dv$ at quadratic order, merely a field-dependent kinetic coefficient.

\begin{theorem}[Cubic ordering identities]\label{cubic}
Set $I_3=\int_MsL\dv$. Then
\begin{equation}
 \rr(A^2BD^{-n})=I_3,\qquad
 \rr(BA^2D^{-n})=-I_3,\qquad
 \rr(ABAD^{-n})=0.
\end{equation}
Furthermore $\rr(f(\phi)A^2BD^{-n})=\int_Mf(\phi)sL\dv$.
\end{theorem}
\begin{proof}
Cyclicity and the Clifford relation give $\langle c(u)c(z)\rangle=-g(u,z)$, where $\langle\cdot\rangle=r^{-1}\tr_S$. With $w=\nabla_vv$ and $h=H(v,v)$ one has $v(s)=2h$, and the actual first-order operators are
\[
 A^2B=2s\nabla_v^S+sL,\quad BA^2=2s\nabla_v^S+sL+4h,
 \quad ABA=2s\nabla_v^S+sL-2c(v)c(w).
\]

Put $w=\nabla_vv$ and $h=g(v,w)$. The zero-order normalized traces of $A^2B$, $BA^2$, and $ABA$ are respectively
\begin{equation}
 sL,\qquad sL+4h,\qquad sL+2h.
\end{equation}
Indeed $v(s)=2h$ and $\nabla^S_v(c(v)\psi)=c(w)\psi+c(v)\nabla^S_v\psi$, while $r^{-1}\tr(c(v)c(w))=-h$. Lemma~\ref{first} applies to each word. Finally $\int_M\operatorname{div}(sv)\dv=\int_M(sL+2h)\dv=0$. A left multiplier $f(\phi)$ introduces no additional symbol derivatives, proving the weighted assertion. The unweighted vanishing of $ABA$ should not be extended to arbitrary weights.

With a weight the same integration instead gives
\[
 \rr(f(\phi)ABAD^{-n})=\int f(\phi)\operatorname{div}(sv)\dv
 =-\int f'(\phi)s^2\dv.
\]

\end{proof}
Consequently the cubic Galileon also has the representation
\begin{equation}
 I_3=\tfrac12\rr([A^2,B]D^{-n}).
\end{equation}
There is no contradiction with the trace property: the displayed product is not itself a commutator of the full pseudodifferential operators.

Also $[A^2,BD^{-n}]=[A^2,B]D^{-n}+B[A^2,D^{-n}]$, so the trace property does not force either summand separately to vanish. 

\subsection{Parity and exact zeros}
Let $\Gamma$ be the spin grading. It anticommutes with $D$ and $A$, and commutes with $B$. Invariance of the residue under conjugation by $\Gamma$ implies that a word with an odd number of $A$'s and trailing $D^{-n}$ has zero residue. With trailing $D^{-n+1}$ an even number of $A$'s instead forces zero. In addition,
\begin{equation}
 \res(AD^{-n+1})=\res([D,\phi D^{-n+1}])=0,
 \qquad \res(BD^{-n})=0.
\end{equation}
Lemma~\ref{first} gives the stronger vanishing of every endomorphism insertion before $D^{-n+1}$ for this unperturbed operator.

If a word $W$ contains $N_A$ copies of $A$, then $\Gamma W\Gamma=(-1)^{N_A}W$. Since $\Gamma D^{-n}\Gamma=D^{-n}$ and $\Gamma D^{-n+1}\Gamma=-D^{-n+1}$, conjugation invariance proves both parity rules. Finally $\rr(BD^{-n})=-\int\Delta\phi\dv=0$ on a closed manifold. Hence passing the parity test is necessary but not sufficient for a nonzero residue.

\section{The four-word functional}
Define
\begin{equation}\label{Pdef}
 P=B^2A^2-AB^2A+A^2B^2-BA^2B,\qquad Q_\phi=\rr(PD^{-n}).
\end{equation}
For $n=6$, this is the single-function specialization of the four-term expression in \cite{WW}, divided by $C_6$. In other even dimensions we use the same word with trailing $D^{-n}$; we do not assert that this replacement preserves the original cocycle interpretation.

\begin{theorem}[Order reduction and curved formula]\label{main}
With the conventions of Section~2,
\begin{equation}\label{mainformula}
 Q_\phi=-2\int_M\left\{s(L^2-|H|^2)-s\Ric(v,v)\right\}\dv.
\end{equation}
This is an equality of integrated functionals, not an assertion that the displayed local density is the unique residue density.
\end{theorem}
\begin{proof}
Write $w=\nabla_vv$, $h=g(v,w)$, $q=|w|^2$, and $t=g(v,\nabla_vw)$.
The definitions imply
\[
 w=H^\sharp(v)=\tfrac12\nabla s,\quad h=H(v,v),\quad q=|H^\sharp(v)|^2,
 \quad v(h)=q+t.
\]
In particular $q=|\nabla s|^2/4$ and $t=v(h)-q$. 
Clifford compatibility gives
\begin{equation}
 K=[B,A]=-2c(w),\quad [B,A^2]=4h,\quad [B,K]=4c(\nabla_vw).
\end{equation}
The algebraic grouping is
\[
 P=B[B,A^2]-A[B^2,A],\quad [B^2,A]=2[B,A]B+[B,[B,A]].
\]
Since $B(4h)=4hB-8v(h)$ and $c(v)c(w)=c(v\wedge w)-h$, it yields the asserted exact order reduction. The trace of the last term is $4t$, whereas $\tr c(v\wedge w)=0$.

Using $[B^2,A]=2KB+[B,K]$, expand \eqref{Pdef} as
\begin{align}
 P&=B[B,A^2]-2AKB-A[B,K]\\
  &=(4h-2AK)B-8(q+t)-4c(v)c(\nabla_vw)\\
  &=4c(v\wedge w)B-8(q+t)-4c(v)c(\nabla_vw).
\end{align}
This is first order. Since $\tr c(v\wedge w)=0$, its covariant zero-order normalized trace is $-8q-4t$. Lemma~\ref{first} therefore yields
\begin{equation}\label{qt}
 Q_\phi=\int_M(-8q-4t)\dv.
\end{equation}
The divergence identity $\operatorname{div}(hv)=Lh+q+t$ now gives
\begin{equation}\label{JQ}
 Q_\phi=4(J-Q),\quad J=\int_MLh\dv,\quad Q=\int_Mq\dv.
\end{equation}
To identify this expression geometrically, set
\begin{equation}
 U=\int_MsL^2\dv,\quad V=\int_Ms|H|^2\dv,\quad
 K_R=\int_Ms\Ric(v,v)\dv.
\end{equation}
The integration-by-parts steps can be read directly from
\begin{align*}
 \operatorname{div}(sLv)&=2Lh+s\,v(L)+sL^2,\\
 \operatorname{div}(sw)&=2q+s|H|^2+s\,v(L)+s\Ric(v,v).
\end{align*}
Indeed $\operatorname{div}w=(\operatorname{div}H)(v)+|H|^2$. 

Integration by parts and \eqref{divh} give, respectively,
\begin{align}
 U&=-2J-\int_Ms\,v(L)\dv,\\
 V&=-2Q-\int_Ms\,v(L)\dv-K_R.
\end{align}
Thus $U-V=2(Q-J)+K_R$. Substitution into \eqref{JQ} proves \eqref{mainformula}.

A useful pointwise check, which also retains the boundary information, is
\[
 4q+2t=s(L^2-|H|^2)-s\Ric(v,v)
 +\operatorname{div}\big((2h-sL)v+sw\big).
\]
Thus equality of the integrated functionals does not assert equality of the two local densities.
\end{proof}

\begin{remark}
The curvature term is not obtained by discarding subleading symbols of a second-order insertion. The insertion first reduces exactly to order one. Its residue is then determined by Lemma~\ref{first}, and Ricci curvature enters through the covariant divergence of the Hessian. This distinction prevents a misleading naive covariantization of the flat formula.
\end{remark}

\section{Comparison with the covariant quartic Galileon}
Normalize the residue action by $S_{\rm res}=-Q_\phi/2$. With the same flat leading term, define
\begin{equation}
 S_{4,\rm cov}=\int_M\left[s(L^2-|H|^2)-\tfrac14Rs^2\right]\dv.
\end{equation}
This is the Riemannian local expression corresponding to the quartic covariant Galileon \cite{DEV}. Equivalently, in the usual Lorentzian Horndeski notation $X=-s/2$, it follows from $G_4(X)=-X^2$ in $G_4R+G_{4X}(L^2-|H|^2)$. An overall coupling is arbitrary.

With $X=-s/2$ and $G_4=-X^2$, one has $G_{4X}=s$ and $G_4R=-Rs^2/4$. 

\begin{corollary}[Exact obstruction]
\begin{equation}\label{obstruction}
 S_{\rm res}-S_{4,\rm cov}
 =\int_Ms\left(\tfrac14Rg_{ab}-\Ric_{ab}\right)v^av^b\dv.
\end{equation}
In particular the actions agree on Ricci-flat backgrounds. On an Einstein manifold,
\begin{equation}
 S_{\rm res}-S_{4,\rm cov}
 =\left(\tfrac14-\tfrac1n\right)\int_MRs^2\dv.
\end{equation}
\end{corollary}
\begin{proof}
Subtract the two displayed action densities and use $\Ric=(R/n)g$ in the Einstein case.

The difference tensor is $(1/4-1/n)Rg$, and $g(v,v)=s$ gives the stated Einstein specialization.
\end{proof}
Thus every four-dimensional Einstein background gives equality of these values, whereas a positive-curvature round six-sphere gives a strictly positive difference for every nonconstant real $\phi$. Equality on a restricted class of backgrounds does not imply equality of the full metric variations of the actions.

Equality at a four-dimensional Einstein metric does not imply equality of unrestricted metric variations: if $T=Rg/4-\Ric$ vanishes at that metric, the difference varies as $\int s\,(\delta_gT)(v,v)\dv$, which need not vanish.

\subsection{An explicit sphere check}
Let $M=S^n_a$ be the round sphere of radius $a$ and let $\phi$ be a Cartesian height coordinate restricted from $\mathrm R^{n+1}$. Then
\begin{equation}
 s=1-\phi^2/a^2,\quad H=-\phi g/a^2,\quad
 L=-n\phi/a^2,\quad \Ric=(n-1)g/a^2.
\end{equation}
For the sphere, let $E$ be a fixed ambient unit vector, $\phi=\langle x,E\rangle$, and $N=x/a$. Tangential projection gives $v=E-\phi x/a^2$. Hence $s=1-\phi^2/a^2$; the tangential part of the ambient derivative of $v$ is $-\phi X/a^2$, proving the Hessian formula. 
To verify the moments, set $u_i=x_i/a$ and $N_0=n+1$. Rotational symmetry gives $\langle u_i^2\rangle=1/N_0$. If $A_0=\langle u_1^4\rangle$ and $B_0=\langle u_1^2u_2^2\rangle$, invariance under $u_1\mapsto(u_1+u_2)/\sqrt2$ gives $A_0=3B_0$, while $1=N_0A_0+N_0(N_0-1)B_0$. Thus $A_0=3/[N_0(N_0+2)]$. 

Using these moments to expand $s^2=(1-u_1^2)^2$ gives
\begin{equation}
 \int_{S^n_a}s^2\dv=\operatorname{vol}(S^n_a)
 \frac{n(n+2)}{(n+1)(n+3)}.
\end{equation}
Consequently the difference in \eqref{obstruction} is
\begin{equation}
 \frac{(n-4)(n-1)}{4a^2}\operatorname{vol}(S^n_a)
 \frac{n(n+2)}{(n+1)(n+3)}.
\end{equation}
This is an explicit nonzero test in dimension six, independently of any boundary contribution.

\section{Odd inverse powers and quadratic higher derivatives}
\subsection{The established spectral Einstein functional}
In our negative Clifford convention, the spectral Einstein theorem of \cite{DSZ} reads
\begin{equation}\label{einstein}
 \rr(c(u)\{D,c(w)\}D^{-n+1})
 =-\tfrac16\int_MG(u^\sharp,w^\sharp)\dv,
 \quad G=\Ric-\tfrac12Rg.
\end{equation}
The sign is important: formulations using positive Clifford generators $\gamma$ have $c=i\gamma$, so the two Clifford insertions multiply the functional by $-1$.
Taking $u=w=d\phi$ and using \eqref{basic} gives
\begin{equation}\label{Ie}
 I_E:=\rr(ABD^{-n+1})=-\tfrac16\int_MG(v,v)\dv.
\end{equation}
This result is included as an application of the known theorem. Since the functional is tensorial in the one-forms, a left scalar weight $f$ gives the same identity with $f$ multiplying the integrand.

\subsection{The established two-derivative insertion formula}
We use the two-covariant-derivative residue calculation of D\k{a}browski, Sitarz and Zalecki \cite{DSZ}, specialized to the spin Dirac operator and to equal vector fields. With the normalization and Clifford convention fixed above, it gives
\begin{equation}\label{two}
 \rr(\nabla^S_v\nabla^S_vD^{-n})
 =\int_M\left(\tfrac16\Ric(v,v)+\tfrac1{24}Rs\right)\dv.
\end{equation}
This is an application of the established residue formula, not a new heat-kernel derivation. The curvature two-form contribution vanishes for two identical vector arguments. A correction from iterated covariant differentiation to the covariant Hessian is a first-order insertion and has zero residue by Lemma~\ref{first}. Scalar normalizations are related by the elementary identity
\begin{equation}
2(4\pi)^{-n/2}/\Gamma(n/2)=(2\pi)^{-n}\operatorname{vol}(S^{n-1}).
\end{equation}

\begin{proposition}
\begin{equation}\label{IB}
 I_B:=\rr(B^2D^{-n})
 =\int_M\left[-L^2+\tfrac23\Ric(v,v)+\tfrac16Rs\right]\dv.
\end{equation}
\end{proposition}
\begin{proof}
Writing $N_v=\nabla_v^S$, the identity $N_vL=LN_v+v(L)$ gives $B^2=4N_v^2+4LN_v+L^2+2v(L)$. The term $4LN_v$ has no covariant zero-order part. Since $\operatorname{div}(Lv)=v(L)+L^2$, its companion scalar terms integrate to $-\int L^2$.  The first term is evaluated by \eqref{two}; the first-order term vanishes by Lemma~\ref{first}. Finally $\int_Mv(L)\dv=-\int_ML^2\dv$.
\end{proof}
Combining \eqref{Ie} and \eqref{IB} eliminates Ricci curvature:
\begin{equation}
 I_B+4I_E=\int_M\left[-L^2+\tfrac12Rs\right]\dv.
\end{equation}
The $L^2$ term has a fourth-order scalar Euler--Lagrange operator. It is therefore not a Galileon merely because it has a residue representation.

\subsection{Residue completion of the quartic action}
For $n>2$, the scalar-curvature heat coefficient gives
\begin{equation}
 \rr(fD^{-n+2})=-\frac{n-2}{24}\int_MfR\dv.
\end{equation}
Consequently Theorem~\ref{main} and the weighted version of \eqref{Ie} imply
\begin{equation}\label{completion}
 S_{4,\rm cov}=-\tfrac12\rr(PD^{-n})
 -6\rr(sAB D^{-n+1})
 -\frac6{n-2}\rr(s^2D^{-n+2}).
\end{equation}
Indeed the second term adds $\int s\Ric(v,v)-Rs^2/2$, and the last adds $\int Rs^2/4$. This completion explicitly uses the additional power $D^{-n+2}$; it is not a claim that the two originally prescribed powers alone suffice with no changes in insertions. The formula is not applicable in dimension two, where its denominator vanishes.

At $n=2$ the latter inverse power becomes the identity, whose multiplication insertion has no degree $-2$ symbol; the division by $n-2$ cannot be used.

\section{The flat coefficient map}
On a flat closed manifold define four integrated residues $T_i$ from the words $B^2A^2$, $AB^2A$, $A^2B^2$, and $BA^2B$, in that order, all followed by $D^{-n}$. The following calculation specifies exactly what can be extracted by changing four coefficients, rather than postulating arbitrary independent invariants.

\begin{proposition}
Let $U=\int sL^2$, $V=\int s|H|^2$, and $Q=\int|Hv|^2$, with the volume measure understood. Then
\begin{align}
 \sum_{i=1}^4\lambda_iT_i={}&
 (-\lambda_1-\lambda_2-\lambda_3+\lambda_4)U\nonumber\\
 &+2(\lambda_1+\lambda_2+\lambda_3)V
 +4(\lambda_1+2\lambda_2+\lambda_3)Q.
\end{align}
\end{proposition}
\begin{proof}
Locally $D^{-n}$ has constant symbol $|\xi|^{-n}\Id$ modulo smoothing terms. Thus even for a second-order differential insertion only the ordinary zero-order coefficient contributes. It can be read by applying the insertion to a locally parallel spinor $\chi$. Successive applications give
\begin{align*}
 B^2A^2\chi&=\{-L(sL+4h)-2v(sL+4h)\}\chi,\\
 AB^2A\chi&=\{4c(v)c(\nabla_vw)+4Lc(v)c(w)-s(L^2+2v(L))\}\chi,\\
 A^2B^2\chi&=-s(L^2+2v(L))\chi,\\
 BA^2B\chi&=\{-sL^2-2v(sL)\}\chi.
\end{align*}

In a flat parallel frame only the zero-order coefficient of each word contributes. With $h=v\cdot Hv$, $q=|Hv|^2$, $t=v\cdot\nabla_v(Hv)$, these coefficients after normalized trace are
\begin{align}
 p_1&=-sL^2-2s\,v(L)-8Lh-8q-8t,\\
 p_2&=-sL^2-2s\,v(L)-4Lh-4t,\\
 p_3&=-sL^2-2s\,v(L),\\
 p_4&=-sL^2-2s\,v(L)-4Lh.
\end{align}
Set $I=\int s\,v(L)\dv$ and $T_0=\int t\dv$, with $J=\int Lh\dv$. The divergence identities give $I=-U-2J$, $T_0=-Q-J$, and $V=-2Q-I$ in flat geometry. Consequently
\[
 T_1=T_3=-U+2V+4Q,\quad T_2=-U+2V+8Q,\quad T_4=U.
\]

Put $J=\int Lh$. Integration of $\operatorname{div}(hv)$ and $\operatorname{div}(sLv)$ yields
\begin{equation}
 (T_1,T_2,T_3,T_4)=(U+4J,\ U+4J+4Q,\ U+4J,\ U).
\end{equation}
In flat geometry $J=Q-(U-V)/2$. Substitution proves the formula.

In particular $U=T_4$, $V=T_1-T_2/2+T_4/2$, and $Q=(T_2-T_1)/4$. The formal coefficient map has kernel spanned by $(1,0,-1,0)$. 
\end{proof}
The coefficient choices $(0,0,0,1)$, $(1,-1/2,0,1/2)$, and $(-1/4,1/4,0,0)$ select respectively $U,V,Q$. The vector $(1,0,-1,0)$ lies in the kernel, while $(1,-1,1,-1)$ selects $-2(U-V)$. This is a spanning statement; it does not claim independence of the resulting functionals in every special field sector. For example, a field depending on only one flat coordinate has $L^2=|H|^2$ and a vanishing quartic Galileon.

\section{Definition on admissible spectral triples}
Let $(\mathcal A,\mathcal H,\mathcal D)$ be a regular finitely summable spectral triple of even metric dimension $n>2$. Assume that its pseudodifferential calculus contains all words below, that the associated zeta functions admit meromorphic continuation with simple poles at the relevant points, and that
\begin{equation}
 f_{\mathcal D}(T)=\mathop{\operatorname{Res}}_{z=0}
       \operatorname{Tr}(T|\mathcal D|^{-z})
\end{equation}
is a trace on that calculus. These are hypotheses, not consequences of finite summability alone. Kernel projections are removed in inverse powers. Fix a positive normalization constant $C$ and set $\R_{\mathcal D}=f_{\mathcal D}/C$.

For $a=a^*\in\mathcal A$ put
\begin{equation}
 A=[\mathcal D,a],\quad B=[\mathcal D^2,a],\quad Z=-A^2,
 \quad P=B^2A^2-AB^2A+A^2B^2-BA^2B.
\end{equation}
On the common smooth domain, $\{\mathcal D,[\mathcal D,a]\}=[\mathcal D^2,a]$. Since $a=a^*$, the bounded commutator $A$ satisfies $A^*=-A$ and $Z=A^*A\geq0$, but need not be central. 

Define the ordered complex functional and its real action by
\begin{align}\label{ext:definition}
 \mathcal F_{\mathcal D}(a)
 ={}&-\tfrac12\R_{\mathcal D}(P|\mathcal D|^{-n})
 -6\R_{\mathcal D}(ZAB\mathcal D|\mathcal D|^{-n})\nonumber\\
 &-\frac6{n-2}\R_{\mathcal D}(Z^2|\mathcal D|^{-n+2}),
 \qquad \mathcal G_{\mathcal D}(a)=\Re\mathcal F_{\mathcal D}(a).
\end{align}
The order $ZAB$ is part of the definition. We do not replace it by a cyclic average or move $Z$ across $B$. Such choices can define different extensions having the same commutative limit. There is no universal spinor-rank normalization for an arbitrary triple; $C$ is specified separately in each model. The definition is homogeneous of degree four in $a$ and invariant under $a\mapsto a+\lambda1$. Unitary equivalence of the complete spectral data leaves it unchanged.

For real $t$, scaling $a$ by $t$ scales $A,B$ by $t$, $Z$ by $t^2$, and every term of the action by $t^4$. Adding $\lambda1$ changes neither commutator. If $\mathcal D'=U\mathcal DU^{-1}$ and $a'=UaU^{-1}$, functional calculus and invariance of the ordinary trace give
\[
 \operatorname{Tr}\big((UTU^{-1})|\mathcal D'|^{-z}\big)=\operatorname{Tr}(T|\mathcal D|^{-z}).
\]
Taking meromorphic residues proves invariance under unitary equivalence of all spectral data. It is not a claim of invariance when only $a$ is conjugated. 

For the ordinary Hilbert-space trace in the definition of $f_{\mathcal D}$, its classical value is the residue including $(2\pi)^{-n}$; accordingly take $C=(2\pi)^{-n}\operatorname{rank}(S)\operatorname{vol}(S^{n-1})$. Equivalently, multiply both $f_{\mathcal D}$ and $C$ by $(2\pi)^n$ to use our earlier residue convention. The normalized functional is the same. Write
\begin{equation}
 v=\nabla\phi,\quad s=|v|^2,\quad H=\nabla^2\phi,\quad L=\Delta\phi.
\end{equation}
For even $n$, spectral calculus gives $|D|^{-n}=D^{-n}$, $D|D|^{-n}=D^{-n+1}$ and $|D|^{-n+2}=D^{-n+2}$ with the stated kernel convention. Together with $Z=s\Id$ these identities reduce the definition exactly to \eqref{completion}.

For $\mathcal D=D$ the definition reduces to
\begin{equation}\label{ext:base}
 \mathcal G_D(\phi)=\int_M\left[s(L^2-|H|^2)-\tfrac14Rs^2\right]\dv.
\end{equation}
In particular $Z=s\Id$ in this setting. General spectral triples need not enjoy this simplification.

\section{An arbitrary endomorphism perturbation}
Let $D_\psi=D+\psi$, with $\psi$ a smooth self-adjoint bundle endomorphism. It commutes with the ordinary scalar $\phi$. Complete its square as
\begin{equation}
 D_\psi^2=\widetilde\nabla^*\widetilde\nabla+E,
 \qquad \widetilde\nabla_a=\nabla_a^S+\omega_a,
 \qquad D_\psi=c^a\widetilde\nabla_a+\Phi.
\end{equation}
The coefficients, written covariantly in an orthonormal frame, are
\begin{align}\label{ext:coeff}
 \omega_a&=-\tfrac12\{c_a,\psi\},&
 \Phi&=\psi-c^a\omega_a,\nonumber\\
 E&=\tfrac14R+c^a\nabla_a\psi+\psi^2
                  +\nabla^a\omega_a+\omega^a\omega_a,\nonumber\\
 \widetilde\Omega_{ab}&=\Omega^S_{ab}
  +\nabla_a\omega_b-\nabla_b\omega_a+[\omega_a,\omega_b].
\end{align}
At a normal-frame center the product rule gives
\[
 (D+\psi)^2=\nabla^{S*}\nabla^S+\{c_a,\psi\}\nabla_a^S+R/4+c_a\nabla_a\psi+\psi^2.
\]
On the other hand $(\nabla^S+\omega)^*(\nabla^S+\omega)=\nabla^{S*}\nabla^S-2\omega_a\nabla_a^S-\nabla_a\omega_a-\omega_a\omega_a$. Comparing coefficients proves \eqref{ext:coeff}; expanding the commutator of the two connections proves its curvature formula. The derivative on $\omega$ is the tensor-product connection, including its one-form index. Since $c_a^*=-c_a$ and $\psi^*=\psi$, $\omega_a^*=-\omega_a$, so the effective connection is Hermitian.

The divergence in $E$ includes the Levi-Civita correction on the one-form index. Put $\av{T}=r^{-1}\tr_S T$ and
\begin{equation}
 \delta e=\av{E}-R/4,\qquad
 \delta\Omega=\widetilde\Omega-\Omega^S.
\end{equation}

\begin{theorem}[Finite perturbation formula]\label{ext:master}
For a closed spin manifold and the definition \eqref{ext:definition},
\begin{align}\label{ext:mastereq}
 \mathcal G_{D_\psi}(\phi)-\mathcal G_D(\phi)
 =\Re\int_M\big[&-3s^2\delta e
 +6s\,v^a\av{A c^b\delta\Omega_{ab}}\nonumber\\
 &+6sL\av{A\Phi}
 +12s\av{A\widetilde\nabla_v\Phi}\big]\dv.
\end{align}
Thus the answer is a finite local polynomial in the indicated fields and their derivatives, with no negative operator powers remaining.
\end{theorem}

\subsection{Why the four-word part is unchanged}
The perturbed commutators satisfy
\begin{equation}
 A=c(v),\qquad B=-L-2\widetilde\nabla_v.
\end{equation}
Although $\widetilde\nabla$ need not be a Clifford connection, one has the special identity
\begin{equation}\label{ext:commomega}
 [\omega_v,A]=-\tfrac12[\{A,\psi\},A]=0,
\end{equation}
because $A^2=-s\Id$. Consequently $\widetilde\nabla_v A=c(\nabla_vv)$. Put $w=\nabla_vv$, $h=g(v,w)$, $q=|w|^2$, and $t=g(v,\nabla_vw)$. The same algebra as in the order-reduction calculation above gives
\begin{equation}
 P=4c(v\wedge w)B-8v(h)-4A\widetilde\nabla_v(c(w)).
\end{equation}
The term involving $[\omega_v,c(w)]$ has zero trace after multiplication by $A$, by \eqref{ext:commomega} and cyclicity.

The special commutator follows from $[\{A,\psi\},A]=\psi A^2-A^2\psi=0$. Furthermore
\[
 \tr\big(A[\omega_v,c(w)]\big)=\tr\big([A,\omega_v]c(w)\big)=0.
\]
This proves the four-word invariance without asserting equality of the perturbed and unperturbed operators themselves.  In a synchronous frame for $\widetilde\nabla$, the first-order insertion residue is its zero-order trace. Hence
\begin{equation}\label{ext:Pinvariant}
 \R_{D_\psi}(P|D_\psi|^{-n})=\int_M(-8q-4t)\dv
 =-2\int_M[s(L^2-|H|^2)-s\Ric(v,v)]\dv.
\end{equation}
This proves perturbation independence of this part, but not of the completed action.

\subsection{The two remaining residues}
Apply Wang's two-derivative insertion formula \cite[Proposition 2.4, Eq.~(2.45)]{WangClifford} to $D_\psi^2=\widetilde\nabla^*\widetilde\nabla+E$. Its potential $V$ is our $E$, its scalar curvature $s$ is our $R$, and its connection curvature is $\widetilde\Omega$. After dividing the fiber trace by $r$ and matching the residue normalization, the insertion tensor is
\begin{equation}\label{ext:kernel}
 K_{ab}=\tfrac16\Ric_{ab}\Id
       +g_{ab}(E/2-R/12)+\tfrac12\widetilde\Omega_{ab}.
\end{equation}
This is the cited covariant residue identity; no heat-kernel proof of it is needed here. The same proposition shows that the correction $\widetilde\nabla_{\nabla_XY}$ between an iterated derivative and its covariant Hessian has zero residue. Left endomorphism multipliers are not differentiated. Expanding $ABD_\psi$ covariantly, its zero-order term is $-LA\Phi-2A\widetilde\nabla_v\Phi$, and its second-order coefficient is $-2Ac^bv^a$. First-order insertions have zero residue in this gauge. For $ABD_\psi$, the second-order coefficient $-2Ac_bv^a$ contracts with $K_{ab}$. The identities $\langle Ac_b\rangle=-v_b$ and $v^aAc_a=A^2=-s\Id$ produce respectively $\Ric(v,v)/3$ and $s\langle E\rangle-Rs/6$; the antisymmetric part gives $-v^a\langle Ac_b\widetilde\Omega_{ab}\rangle$. The zero-order term supplies the two $\Phi$ contributions. 

It follows that
\begin{align}\label{ext:Einsert}
 \R_{D_\psi}(AB D_\psi|D_\psi|^{-n})
 =\int_M\big[&-L\av{A\Phi}-2\av{A\widetilde\nabla_v\Phi}
 +\tfrac13\Ric(v,v)\nonumber\\
 &+s\av E-Rs/6-v^a\av{Ac^b\widetilde\Omega_{ab}}\big]\dv.
\end{align}
An arbitrary left scalar weight multiplies this local formula. Also
\begin{equation}\label{ext:scalarheat}
 \R_{D_\psi}(s^2|D_\psi|^{-n+2})
 =\frac{n-2}{2}\int_Ms^2(R/6-\av E)\dv.
\end{equation}
For the unperturbed spin curvature,
\[
 \Omega^S_{ab}=\tfrac14R_{abcd}c_cc_d,\quad
 \langle c_ec_bc_cc_d\rangle=\delta_{eb}\delta_{cd}-\delta_{ec}\delta_{bd}+\delta_{ed}\delta_{bc}.
\]
Contraction gives $v^a\langle Ac_b\Omega^S_{ab}\rangle=\Ric(v,v)/2$. Subtracting the unperturbed second residue and multiplying by $-6s$ gives the coefficients $-6s^2\delta e$, $6sv^a\langle Ac_b\delta\Omega_{ab}\rangle$, $6sL\langle A\Phi\rangle$, and $12s\langle A\widetilde\nabla_v\Phi\rangle$. The third residue contributes $+3s^2\delta e$. Their sum is \eqref{ext:mastereq}; this is an exact finite difference, not a small-$\psi$ expansion. The second-order insertion is supplied directly by \cite[Eq.~(2.45)]{WangClifford}; the potential convention is $D_\psi^2=\widetilde\nabla^*\widetilde\nabla+E$.

\section{One-form and three-form perturbations}
\subsection{An imaginary Clifford one-form}
Let $\theta=V^\flat$ for a real vector field $V$ and put $\psi=ic(\theta)$. Since $c(\theta)^*=-c(\theta)$, this is a self-adjoint perturbation. The Clifford relation gives
\[
 \{c_a,ic(\theta)\}=-2iV_a\Id,
 \qquad \omega_a=iV_a\Id,
 \qquad c^a\omega_a=ic(\theta)=\psi.
\]
Thus $\Phi=0$. To compute the potential, split the tensor $\nabla_a\theta_b$ into its symmetric and antisymmetric parts:
\[
 c^ac^b\nabla_a\theta_b
 =-\nabla^a\theta_a\Id+\tfrac12c^ac^b(d\theta)_{ab}
 =-\operatorname{div}V\Id+c(d\theta).
\]
Consequently $c^a\nabla_a\psi=-i\operatorname{div}V+ic(d\theta)$, whereas $\nabla^a\omega_a=i\operatorname{div}V$. Also $\psi^2=|V|^2\Id$ and $\omega^a\omega_a=-|V|^2\Id$. The scalar and divergence terms cancel separately in \eqref{ext:coeff}. Since the $\omega_a$ are scalar endomorphisms, their mutual commutators vanish. We obtain
\begin{equation}
 \omega_a=iV_a\Id,\quad \Phi=0,\quad
 \delta E=ic(d\theta),\quad
 \delta\Omega_{ab}=i(d\theta)_{ab}\Id.
\end{equation}
For a two-form $\beta$, normalized Clifford trace gives
\[
 \langle c(\beta)\rangle
 =\tfrac12\beta_{ab}\langle c^ac^b\rangle
 =-\tfrac12\beta_{ab}\delta^{ab}=0.
\]
Hence $\delta e=0$. The remaining curvature contraction is
\[
 v^a\langle Ac^b\delta\Omega_{ab}\rangle
 =-iv^av^b(d\theta)_{ab}=0,
\]
because $v^av^b$ is symmetric and $d\theta$ is alternating. All four terms in \eqref{ext:mastereq} therefore vanish, proving
\begin{equation}\boxed{\mathcal G_{D+ic(V)}(\phi)=\mathcal G_D(\phi).}\end{equation}
This holds without requiring $d\theta=0$. It is a cancellation in the specified residue contractions and does not identify a non-flat connection with a pure gauge.

\subsection{A real three-form}
Torsion-sensitive spectral functionals have been studied independently in \cite{SpectralTorsion}; here we compute this particular quartic completion. Let $T$ be a real three-form and set $\psi=\lambda c(T)$ for $\lambda\in\mathrm R$, with
\[
 c(T)=\frac1{3!}T_{abc}c^ac^bc^c,
 \qquad |T|^2=\frac1{3!}T_{abc}T^{abc}.
\]
For a real $p$-form $\eta$, reversing the $p$ skew-adjoint generators gives $c(\eta)^*=(-1)^{p(p+1)/2}c(\eta)$; thus $c(T)^*=c(T)$. Moving $c_a$ across the three factors and collecting contractions yields
\[
 \{c_a,c(T)\}=-2c(\iota_{e_a}T),
 \qquad \sum_a c_ac(\iota_{e_a}T)=3c(T).
\]
For the second identity, the wedge part counts each of the three slots once, while repeated contraction of an alternating tensor vanishes. If $\alpha_a=\iota_{e_a}T$, it follows that $\omega_a=\lambda c(\alpha_a)$ and $\Phi=\lambda c(T)-3\lambda c(T)$.

In the full spin trace, distinct pure Clifford degrees have zero trace pairing. In particular
\[
 \langle c(T)^2\rangle=|T|^2,
 \qquad \langle c(\alpha_a)^2\rangle=-|\alpha_a|^2,
 \qquad \sum_a|\alpha_a|^2=3|T|^2.
\]
The last identity follows from
$\sum_a|\alpha_a|^2=\tfrac12\sum_{a,i,j}T_{aij}^2$.
The endomorphism $c^a\nabla_a c(T)$ has only Clifford degrees two and four, and $\nabla^a\omega_a$ has degree two. Neither has a scalar Clifford component. Taking the trace of the potential in \eqref{ext:coeff} therefore gives
\[
 \delta e=\lambda^2\langle c(T)^2\rangle
       +\lambda^2\sum_a\langle c(\alpha_a)^2\rangle
       =-2\lambda^2|T|^2.
\]
We have proved
\begin{equation}
 \omega_a=\lambda c(\iota_{e_a}T),\qquad
 \Phi=-2\lambda c(T),\qquad \delta e=-2\lambda^2|T|^2.
\end{equation}
The ordinary derivative $\nabla_v^S\Phi$ still has pure degree three, so its pairing with $A=c(v)$ vanishes. The effective derivative adds $[\omega_v,\Phi]$, but cyclicity and \eqref{ext:commomega} give
\[
 \langle A[\omega_v,\Phi]\rangle
 =\langle[A,\omega_v]\Phi\rangle=0.
\]
Thus
\begin{align}
 \langle A\Phi\rangle&=\langle A\widetilde\nabla_v\Phi\rangle=0.
\end{align}
It remains to compute the curvature contraction. For any two-form $\beta$, the four-generator trace identity yields
\begin{align*}
 \langle Ac_bc(\beta)\rangle
 &=\tfrac12v^i\beta_{jl}
   (\delta_{ib}\delta_{jl}-\delta_{ij}\delta_{bl}+\delta_{il}\delta_{bj})\\
 &=-\tfrac12v^i\beta_{ib}+\tfrac12v^i\beta_{bi}
 =-v^i\beta_{ib}.
\end{align*}
At a normal-frame center,
\[
 \delta\Omega_{ab}
 =\lambda c(\iota_{e_b}\nabla_{e_a}T-\iota_{e_a}\nabla_{e_b}T)
  +\lambda^2[c(\alpha_a),c(\alpha_b)].
\]
The derivative term contributes
\[
 -\lambda\sum_{a,b,i}v^av^i
 \big((\nabla_{e_a}T)_{bib}-(\nabla_{e_b}T)_{aib}\big)=0.
\]
Indeed a covariant derivative of a three-form remains alternating in its three form slots. The first summand has repeated slots $b$; in the second, interchanging $a$ and $i$ reverses the sign of the form but preserves $v^av^i$. These arguments are tensorial, so the calculation at the normal-frame center proves pointwise cancellation everywhere; it does not assume $\nabla T=0$.

For the quadratic term the assertion is immediate when $v=0$. Otherwise choose an orthonormal frame with $v=\rho e_1$, where $\rho=|v|$. Cyclicity rewrites the contraction as
\begin{align*}
 &\lambda^2\rho^2\sum_b
   \langle c_1c_b[c(\alpha_1),c(\alpha_b)]\rangle\\
 &\hspace{12mm}=\lambda^2\rho^2\sum_b
   \langle[c_1c_b,c(\alpha_1)]c(\alpha_b)\rangle.
\end{align*}
The $b=1$ summand vanishes since $c_1c_1=-\Id$. For $b\ne1$, use
$c(\alpha_1)=\sum_{j<l}T_{1jl}c_jc_l$ and the Clifford relation to find
\[
 [c_1c_b,c(\alpha_1)]=-2\sum_jT_{1bj}c_1c_j,
 \qquad \langle c_1c_jc(\alpha_b)\rangle=-T_{b1j}=T_{1bj}.
\]
The contraction is consequently
\[
 -2\lambda^2\rho^2\sum_{b,j}T_{1bj}^2
 =-4\lambda^2|\iota_vT|^2,
 \qquad |\iota_vT|^2=\tfrac12\rho^2\sum_{b,j}T_{1bj}^2.
\]
Together with the derivative cancellation, this proves
\begin{align}
 v^a\langle Ac^b\delta\Omega_{ab}\rangle
 &=-4\lambda^2|\iota_vT|^2.
\end{align}
Substituting the three computed quantities into \eqref{ext:mastereq}, the potential contributes $6\lambda^2s^2|T|^2$, the curvature contributes $-24\lambda^2s|\iota_vT|^2$, and the two $\Phi$ terms vanish. Therefore
\begin{equation}\boxed{
 \mathcal G_{D+\lambda c(T)}(\phi)
 =\mathcal G_D(\phi)+6\lambda^2\int_M
 [s^2|T|^2-4s|\iota_vT|^2]\dv.}
\end{equation}
The coefficient depends on how the geometric torsion enters the Dirac operator. For example, the convention $\psi=3c(T)/4$ means substituting $\lambda=3/4$ into this formula.

\section{de Rham and Einstein--Yang--Mills geometries}
\subsection{The full de Rham complex}
On a closed oriented even-dimensional manifold take $\mathcal D=d+\delta$ on the full complex exterior bundle. Its rank is $\sum_{p=0}^n\binom np=2^n$, and its Clifford action is
\[
 c(\alpha)=\varepsilon(\alpha)-\iota_{\alpha^\sharp},
 \qquad d+\delta=c(e^a)\nabla_a^\Lambda.
\]
The identity $\iota_X\varepsilon(\alpha)+\varepsilon(\alpha)\iota_X=\alpha(X)\Id$ proves the same negative Clifford relation as in Section 2. Metric compatibility makes $\nabla^\Lambda$ a Clifford connection. Thus the scalar commutators and the exact four-word reduction hold unchanged, with normalized exterior trace and normalization constant $2^n\operatorname{vol}(S^{n-1})$.

To compute the remaining traces, work on a contractible coordinate neighborhood, where a spin module exists regardless of the global topology. The complex Clifford algebra is locally $\operatorname{End}(S)$, and its left module on forms identifies with
\[
 \Lambda^\bullet T^*M\otimes\mathbb C\simeq S\otimes S^*,
 \qquad \nabla^\Lambda=\nabla^S\otimes1+1\otimes\nabla^{S^*}.
\]
The dimensions agree, $2^n=r^2$. Ordinary Clifford multiplication acts on the first factor. Writing $F_{ab}=\Omega^{S^*}_{ab}$, the connection curvature and Weitzenbock potential are
\[
 \Omega^\Lambda_{ab}=\Omega^S_{ab}\otimes1+1\otimes F_{ab},
 \qquad E_\Lambda=\tfrac14R\Id+\tfrac12c^ac^b\otimes F_{ab}.
\]
The second formula follows by expanding $c^ac^b\nabla_a\nabla_b$: its symmetric part is the connection Laplacian, while its antisymmetric part contracts the curvature. The spin curvature gives $R/4$ and the remaining curvature gives the displayed twist term.
Normalized traces factor over the two factors. Hence
\begin{align*}
 \langle E_\Lambda\rangle-R/4
 &=-\frac1{2r}\sum_{a,b}\delta^{ab}\tr_{S^*}(F_{ab})=0,\\
 v^a\langle c(v)c^b(1\otimes F_{ab})\rangle
 &=-\frac1r\sum_{a,b}v^av^b\tr_{S^*}(F_{ab})=0.
\end{align*}
The first uses $F_{aa}=0$, and the second uses antisymmetry in $a,b$. Together with the spin contraction established above, these calculations prove
\begin{equation}
 \langle E_\Lambda\rangle=R/4,\qquad
 v^a\langle c(v)c^b\Omega^\Lambda_{ab}\rangle=\Ric(v,v)/2.
\end{equation}
These are tensorial identities between globally defined quantities, so their local verification suffices without a global spin structure. Substitution into the two-derivative insertion formula gives the same Einstein insertion as for the spin operator; the scalar residue also agrees because its normalized potential trace is $R/4$. Combining these with the unchanged four-word term gives
\begin{equation}\boxed{\mathcal G_{d+\delta}(\phi)=\int_M[s(L^2-|H|^2)-Rs^2/4]\dv.}\end{equation}
The complete exterior trace is essential: $d+\delta$ changes form degree, and the potential on a single degree need not have normalized trace $R/4$. The metric and Einstein ingredients agree with the independent Hodge--Dirac analysis \cite{Hodge}.

\subsection{A twisted spin Dirac operator}
Let $E_0$ be a rank-$k$ Hermitian bundle with a unitary connection, of curvature $F_{ab}$. The Yang--Mills case is included; the calculation below does not require its field equation. On $S\otimes E_0$ use
\[
 \nabla^{S\otimes E_0}=\nabla^S\otimes1+1\otimes\nabla^{E_0},
 \qquad D_{E_0}=c(e^a)\nabla^{S\otimes E_0}_a,
\]
and let the scalar act as $\phi\Id$. Normalize by $rk\operatorname{vol}(S^{n-1})$. Since the twisted connection is Clifford-compatible, $[D_{E_0},\phi]=c(d\phi)$ and $[D_{E_0}^2,\phi]=-L-2\nabla^{S\otimes E_0}_v$. All commutator steps proving the four-word formula therefore still apply.

The square and curvature are explicitly
\[
 D_{E_0}^2=(\nabla^{S\otimes E_0})^*\nabla^{S\otimes E_0}+E_{E_0},
 \qquad E_{E_0}=\tfrac14R\Id+\tfrac12c^ac^b\otimes F_{ab},
\]
\[
 \Omega^{S\otimes E_0}_{ab}=\Omega^S_{ab}\otimes1+1\otimes F_{ab}.
\]
Taking the full normalized trace of the potential gives
\[
 \langle E_{E_0}\rangle-R/4
 =-\frac1{2k}\sum_{a,b}\delta^{ab}\tr_{E_0}(F_{ab})=0.
\]
Likewise, the extra connection-curvature contraction is
\begin{equation}
 v^a\langle c(v)c^b\otimes F_{ab}\rangle
 =-v^av^b\tr_{E_0}(F_{ab})/k=0.
\end{equation}
Neither computation assumes $\tr_{E_0}F=0$: the contractions vanish by the symmetry of $\delta^{ab}$ and $v^av^b$ against $F_{ab}=-F_{ba}$. The connection is already Clifford-compatible, so there is no extra $\Phi$ term. Each of the three residues in \eqref{ext:definition} now equals its normalized spin counterpart, and
\begin{equation}\boxed{\mathcal G_{D_{E_0}}(\phi)=\mathcal G_D(\phi).}\end{equation}
Terms quadratic in $F$ occur at a higher heat order than the one measured here. Thus this identity concerns the twisted-Dirac interpretation of the Einstein--Yang--Mills model, without producing a Yang--Mills energy term in this particular functional. Additional finite Dirac or Higgs endomorphisms require the corresponding potential and $\Phi$ terms of Theorem~\ref{ext:master}.

\section{The equal-scalar two-sheet model}
Take $\mathcal A=C^\infty(M)\oplus C^\infty(M)$, $\mathcal H=L^2(S)\otimes\mathrm C^2$, and
\begin{equation}
 D_2=D\otimes1+\Gamma\otimes M(x),\qquad
 M=\begin{pmatrix}0&\mu(x)\\\overline\mu(x)&0\end{pmatrix},\qquad
 a=\begin{pmatrix}\phi&0\\0&\phi\end{pmatrix}.
\end{equation}
Here $\Gamma$ is the spin grading, $\Gamma^2=1$, and $\{\Gamma,c^a\}=0$. The residue is divided by the total fiber rank $2r$. In particular
\[
 \langle X\otimes Y\rangle
 =\frac{\tr_S X}{r}\frac{\tr_{\mathbb C^2}Y}{2}.
\]
The lower off-diagonal entry $\overline\mu$ ensures that $M^*=M$, even when $\mu$ is complex. Since the scalar is the same on both sheets, $[\Gamma\otimes M,a]=0$ and $A=c(d\phi)\otimes1$. Writing $\nabla_aM=\partial_aM$, expansion of the square gives
\begin{align*}
 D_2^2&=D^2\otimes1
 +(c^a\Gamma+\Gamma c^a)\otimes M\nabla_a^S
 +c^a\Gamma\otimes\partial_aM+1\otimes M^2\\
 &=D^2\otimes1+c^a\Gamma\otimes\partial_aM+1\otimes M^2.
\end{align*}
Here the derivative in the middle term acts on the spinor, while the last derivative acts on $M$; anticommutation kills only the former. Moreover $\{c_a,\psi\}=0$, so the effective connection is unchanged.

For $\psi=\Gamma\otimes M$ one has
\begin{equation}
 \omega=0,\quad\Phi=\psi,\quad
 \delta E=c^a\Gamma\otimes\partial_a M+1\otimes M^2,
 \quad\delta\Omega=0.
\end{equation}
Conjugation by $\Gamma$ changes the sign of $c^a\Gamma$:
\[
 \Gamma(c^a\Gamma)\Gamma=-c^a\Gamma,
 \qquad \tr_S(c^a\Gamma)=0.
\]
Consequently
\begin{align*}
 \langle A\Phi\rangle
 &=v_a\langle c^a\Gamma\rangle_S\,\tr(M)/2=0,\\
 \langle A\nabla_v\Phi\rangle
 &=v_av^b\langle c^a\Gamma\rangle_S\,\tr(\partial_bM)/2=0,\\
 \langle c^a\Gamma\otimes\partial_aM\rangle&=0.
\end{align*}
Direct matrix multiplication gives
\[
 M^2=\begin{pmatrix}|\mu|^2&0\\0&|\mu|^2\end{pmatrix},
 \qquad \delta e=\tfrac12\tr(M^2)=|\mu|^2.
\]
Since $\delta\Omega=0$, the sole remaining term in \eqref{ext:mastereq} is $-3s^2\delta e$. Thus
\begin{equation}\boxed{
 \mathcal G_{D_2}(\phi,\phi)=\mathcal G_D(\phi)
       -3\int_M|\mu|^2|\nabla\phi|^4\dv.}
\end{equation}
This remains true for spatially varying $\mu$: its derivatives do not survive these traces. At $\mu=0$ normalization removes the double multiplicity. Different scalars on the two sheets would make $[\Gamma\otimes M,a]$ nonzero and invalidate the scalar-square reduction; that is a different problem.

More explicitly,
\[
 [M,\operatorname{diag}(\phi_1,\phi_2)]
 =\begin{pmatrix}
 0&\mu(\phi_2-\phi_1)\\
 \overline\mu(\phi_1-\phi_2)&0
 \end{pmatrix}.
\]
This adds a finite component to $A$; the equal-scalar derivation cannot be applied after simply replacing $\phi$ by one of the two fields.

\section{The standard flat noncommutative torus}
We use the toroidal calculus and residue trace developed in \cite{HaLeePonge,Ponge}. Let $\mathcal A_\Theta$ be the smooth torus with canonical trace $\tau$ and commuting real derivations $\delta_j$, with $\delta_j(U^k)=ik_jU^k$. Use the standard flat Dirac operator $D=c^j\delta_j$. Let $a=a^*$ be arbitrary, not necessarily central, and put
\begin{equation}
 A=c^j\delta_j a,\qquad b=-\delta_j\delta_j a,\qquad b_j=-2\delta_j a,
 \qquad \mathcal L(F)=bF+b_j\delta_jF.
\end{equation}
All coefficients act on the left; $\mathcal L$ acts on matrix-valued torus elements. The trace used below is $\tau\circ r^{-1}\tr_S$. In general $A^2$ is not scalar.

Indeed, with $a_i=\delta_i a$, splitting the sum over $i,j$ into its diagonal and off-diagonal parts gives
\[
 A^2=-\sum_i a_i^2\Id+\sum_{i<j}c_ic_j[a_i,a_j].
\]
Although $\delta_i\delta_j=\delta_j\delta_i$, the elements $a_i$ and $a_j$ need not commute. The first commutator with $D^2=-\sum_j\delta_j^2$ is
\[
 B(F)=-\sum_j\big(\delta_j^2(aF)-a\delta_j^2F\big)
 =-(\delta_j^2a)F-2(\delta_ja)\delta_jF=\mathcal L(F).
\]
This product rule fixes both the signs and the left order of the coefficients.

\begin{theorem}[Finite torus polynomial]
For the ordered definition \eqref{ext:definition} and the standard flat triple,
\begin{align}\label{ext:torusform}
 \mathcal G_D(a)=-\tfrac12\Re\,\tau\av{
 \mathcal L(\mathcal L(A^2))-A\mathcal L(\mathcal L(A))
       +A^2\mathcal L(b)-\mathcal L(A^2b)}.
\end{align}
The odd-power term and scalar-curvature term in \eqref{ext:definition} vanish individually.
\end{theorem}
\begin{proof}
Write a differential insertion with every derivative on the right as $Q=\sum_{|\alpha|\leq q}q_\alpha\delta^\alpha$. Its zero-order coefficient is $q_0=Q(1)$. Modulo smoothing terms, the right factor $|D|^{-n}$ has the constant scalar symbol $|\xi|^{-n}\Id$. All base derivatives of this symbol vanish, so symbol composition contributes no derivative corrections. A term of differential degree $j$ has degree $j-n$ in the product; only $j=0$ has degree $-n$. The normalized residue is therefore $\tau\langle q_0\rangle$. The use of $Q(1)$ reads the coefficient of the differential operator $Q$; it does not apply an inverse power of $D$ to its kernel.

Since $B(F)=\mathcal L(F)$, successive application from the right gives
\begin{align*}
 (B^2A^2)(1)&=\mathcal L(\mathcal L(A^2)),\\
 (AB^2A)(1)&=A\mathcal L(\mathcal L(A)),\\
 (A^2B^2)(1)&=A^2\mathcal L(b),\\
 (BA^2B)(1)&=\mathcal L(A^2b),\qquad B(1)=b.
\end{align*}
Combining these with the signs in $P$ proves the four-word part of \eqref{ext:torusform}. For the second residue, $D(1)=0$ implies $(ZABD)(1)=0$. This proves the vanishing without moving $Z$, $A$, or $B$ through the rightmost derivative. For the third residue, $Z^2$ acts by left multiplication and $|D|^{-n+2}$ has only its constant homogeneous symbol of degree $-n+2$. Their product has no degree $-n$ component. Both remaining residues therefore vanish individually.
\end{proof}
This is a finite differential polynomial, not an unevaluated pseudodifferential residue. For the explicit expansion, apply the derivation rule to
\[
 \mathcal L^2(F)=b(bF+b_j\delta_jF)
 +b_i\delta_i(bF+b_j\delta_jF).
\]
The second term splits into
$b_i(\delta_i b)F+b_ib\delta_iF+b_i(\delta_i b_j)\delta_jF+b_ib_j\delta_i\delta_jF$.
Relabeling the index of $b_ib\delta_iF$ and grouping by derivative order yields the following expression.

For implementation one may expand
\begin{equation}
 \mathcal L^2(F)=(b^2+b_i\delta_i b)F
 +(bb_j+b_jb+b_i\delta_i b_j)\delta_jF
 +b_i b_j\delta_i\delta_jF.
\end{equation}
The products retain the displayed order.

The trace identity $\tau(\delta_jx)=0$, applied to $xy$, gives
\[
 \tau((\delta_jx)y)=-\tau(x\delta_jy).
\]
This moves derivatives by integration by parts while preserving the product order. At $\Theta=0$, the field derivatives commute, so $A^2=-s\Id$ and the flat coefficient calculation of Section 7 applies. In its notation the trace of $P$ is $-2(U-V)$; multiplication by $-1/2$ gives the flat quartic action with the volume normalization corresponding to $\tau$. At $\Theta=0$ the expression reduces to the flat quartic Galileon by integration by parts. The dependence on $\Theta$ for noncentral $a$ lies in these ordered products and the trace; it must not be erased by imposing $[\delta_i a,\delta_j a]=0$. For $a$ in a single one-generator commutative subalgebra the ordinary one-variable cancellation gives zero. A conformally perturbed torus Dirac operator is not covered by the flat-symbol proof.

\section{Boundary extensions and their inequivalence}\label{boundarysection}
Let $M$ have smooth boundary and fix an extension of its Dirac-type data across a collar into a double. Assume the transmission property. Let $T_+=r^+Te^+$ denote truncation and let $\widetilde{\Res}$ be the Fedosov--Golse--Leichtnam--Schrohe residue \cite{FGLS}. Related geometric boundary-residue calculations appear in \cite{WangBoundary,WWBoundary}. There is no boundary extension determined by the closed formula alone: one must select an operator in the boundary calculus.

\subsection{Pure truncation: a fully evaluated spin formula}
Define
\begin{equation}
 \mathcal T=-\tfrac12P D^{-n}-6sAB D^{-n+1}
                   -\frac6{n-2}s^2D^{-n+2},\qquad
 \mathcal G^{\rm pure}=C_n^{-1}\widetilde{\Res}(\mathcal T_+).
\end{equation}
There is no Green component in this prescription. Its residue is the integral of the interior residue density over $M$. Nevertheless converting that density to the usual Galileon density produces a Stokes boundary term.

\begin{theorem}[Pure-truncation boundary formula]
For the unperturbed spin Dirac operator, with outward unit normal $\nu$,
\begin{align}\label{ext:pure}
 \mathcal G^{\rm pure}(\phi)
 ={}&\int_M[s(L^2-|H|^2)-Rs^2/4]\dv\nonumber\\
 &+\int_{\partial M}\left[
 (2H(v,v)-sL)\,\partial_\nu\phi+sH(\nu,v)
 \right]dS.
\end{align}
\end{theorem}
\begin{proof}
The three pointwise identities needed above are
\[
 \operatorname{div}(hv)=Lh+q+t,\quad
 \operatorname{div}(sLv)=2Lh+s\,v(L)+sL^2,
\]
\[
 \operatorname{div}(sw)=2q+s|H|^2+s\,v(L)+s\Ric(v,v).
\]
Their outward fluxes are $h\partial_\nu\phi$, $sL\partial_\nu\phi$, and $sH(\nu,v)$. 

Keep the boundary fluxes in the proof of Theorem~\ref{main}. With $J=\int Lh$, $Q=\int q$, $U=\int sL^2$, $V=\int s|H|^2$, and $K=\int s\Ric(v,v)$, Stokes' theorem gives
\begin{align}
 -\tfrac12\int_M(-8q-4t)\dv
 &=2(Q-J)+2\int_{\partial M}h\partial_\nu\phi\,dS,\\
 U-V&=2(Q-J)+K
 +\int_{\partial M}[sL\partial_\nu\phi-sH(\nu,v)]dS.
\end{align}
The other two residue densities are already the pointwise tensorial curvature corrections and require no integration by parts. Combining them proves \eqref{ext:pure}.
\end{proof}
This boundary term is not a claim about the counterterm required for a well-posed Dirichlet variational problem. If $d\phi$ vanishes in a collar, it vanishes. Merely requiring $\partial_\nu\phi=0$ does not in general eliminate $sH(\nu,v)$.

To see this directly, $v$ is then tangential. With $\mathrm{II}(X,Y)=g(\nabla_X\nu,Y)$, differentiate $g(v,\nu)=0$ along $v$:
\[
 0=v(g(v,\nu))=g(\nabla_vv,\nu)+g(v,\nabla_v\nu)
   =H(v,\nu)+\mathrm{II}(v,v).
\]
Thus the remaining flux is $-s\mathrm{II}(v,v)$, which need not vanish.

\subsection{Products of truncations: the reference-paper prescription}
To specify a concrete factorized variant, put
\begin{align}
 (U_1,V_1)&=(P D^{-2},D^{-n+2}),\\
 (U_2,V_2)&=(sAB D^{-2},D^{-n+3}),\\
 (U_3,V_3)&=(s^2D^{-1},D^{-n+3}).
\end{align}
For the scalar geometric setting their leading orders are respectively $(-1,2-n)$, $(-1,3-n)$, and $(-1,3-n)$. Define
\begin{equation}
 \mathcal G^{\rm fact}=C_n^{-1}\Re\widetilde{\Res}\left[
 -\tfrac12(U_1)_+(V_1)_+-6(U_2)_+(V_2)_+
 -\frac6{n-2}(U_3)_+(V_3)_+\right].
\end{equation}
Truncation is not multiplicative:
\[
 U_+V_+-(UV)_+=-r^+U(1-e^+r^+)Ve^+.
\]
The right side is the singular Green remainder represented by the boundary symbol formula. 

This has the same interior density as the pure truncation, but generally an additional singular Green residue. The additional boundary density for a pair $(U,V)$ is, in the usual left-symbol convention,
\begin{align}\label{ext:bformula}
 \mathcal B(U,V)=\int_{|\xi'|=1}\int_{\mathrm R}
 \sum\frac{(-i)^{|\alpha|+j+k+1}}{\alpha!(j+k+1)!}
 \tr\big[&\partial_{x_n}^j\partial_{\xi'}^\alpha\partial_{\xi_n}^k
        \sigma_r^+(U)\nonumber\\[-2pt]
 &\cdot\partial_{x'}^\alpha\partial_{\xi_n}^{j+1}\partial_{x_n}^k
        \sigma_\ell(V)\big]d\xi_n\,dS(\xi').
\end{align}
The finite sum satisfies $r+\ell-j-k-|\alpha|-1=-n$. Boundary normal and projection conventions must be kept consistent; $x_n$ here is the inward collar coordinate, while \eqref{ext:pure} uses the outward geometric normal.
Thus
\begin{equation}
 \mathcal G^{\rm fact}=\mathcal G^{\rm pure}
 +C_n^{-1}\Re\int_{\partial M}
 [-\tfrac12\mathcal B(U_1,V_1)-6\mathcal B(U_2,V_2)
 -\tfrac6{n-2}\mathcal B(U_3,V_3)].
\end{equation}
For the first pair the order condition has zero loss and only principal symbols contribute. For each of the other pairs the loss is one, giving the familiar five cases: one tangential derivative, one left normal derivative, one right normal derivative, or one subleading symbol in either factor.

In detail, write $r=-1-a$, where $a\geq0$ is the loss in the left symbol. For the first pair, $\ell=2-n-b$, so the order condition becomes
\[
 a+b+j+k+|\alpha|=0.
\]
For the other two pairs, $\ell=3-n-b$, and it becomes
\[
 a+b+j+k+|\alpha|=1.
\]
All five terms are nonnegative integers. The five cases are consequently $(a,b,j,k,|\alpha|)=(1,0,0,0,0)$, $(0,1,0,0,0)$, $(0,0,1,0,0)$, $(0,0,0,1,0)$, and $(0,0,0,0,1)$, the last including the sum over tangential derivative directions. This boundary-symbol trace is distinct from the Stokes flux in the pure-truncation formula. The five cases must be evaluated for the present insertions; a cancellation for a different curvature-recovering antisymmetrization cannot be assumed.

\subsection{Evaluation of the Green contribution on warped collars}
We now evaluate the boundary sum for the unperturbed spin Dirac operator. Assume
\begin{equation}\label{warped}
 g=h(x_n)^{-1}g_{\partial M}+dx_n^2,\qquad h(0)=1,
 \quad N=\partial_{x_n},\quad K=\operatorname{tr}_{T\partial M}(\nabla N).
\end{equation}
Here $N$ is inward and $K=-(n-1)h'(0)/2$.

Indeed, for tangential indices $a,b$, $\partial_ng_{ab}|_{x_n=0}=-h'(0)g_{ab}$ and $g_{an}=0$, $g_{nn}=1$. Hence
\[
 \Gamma^b_{an}=\tfrac12g^{bc}\partial_ng_{ac}
 =-\tfrac12h'(0)\delta_a^b,\qquad \Gamma^j_{nn}=0.
\]
Taking the tangential trace proves the formula for $K$, and $\Gamma^j_{nn}=0$ proves $\nabla_NN=0$. Put
\begin{equation}
 k=m-1,\quad d=2k+1,\quad p=g(v,N),\quad s_N=2H(N,v),
 \quad H_{NN}=H(N,N),
\end{equation}
and define the dimension constants
\begin{equation}
 \beta_k=4^{-k}\binom{2k}{k},\qquad
 \kappa_n=\frac{\operatorname{vol}(S^{n-2})\pi\beta_k}
                    {\operatorname{vol}(S^{n-1})},\quad
 b_k=\frac{k}{2(k+1)},\quad t_k=\frac1{2(k+1)},
\end{equation}
\begin{equation}
 u_k=\frac{k}{2(k+2)},\qquad v_k=\frac{k}{(k+1)(k+2)}.
\end{equation}
All traces and sphere factors are normalized as in the closed sections.

Metric compatibility and the geodesic normal field give
\[
 N(s)=2g(\nabla_Nv,v)=2H(N,v)=s_N,
 \qquad N(p)=g(\nabla_Nv,N)+g(v,\nabla_NN)=H_{NN}.
\]
These identities will be used in differentiating the scalar weights of the boundary kernels.

\begin{lemma}[Two boundary kernels]\label{kernels}
Let $\mathcal b$ denote the Green boundary density of a product of truncations after division by $C_n$. On the collar \eqref{warped},
\begin{equation}\label{scalarboundary}
 \mathcal b(fD^{-1},D^{-n+3})=\kappa_n b_k N(f).
\end{equation}
For $\mathcal U=f c(Z)D c(W)D^{-2}$ and $\mathcal V=D^{-n+3}$,
\begin{align}\label{cliffboundary}
 \kappa_n^{-1}\mathcal b(\mathcal U,\mathcal V)
 ={}&u_kN(fg(Z,W))-v_kN(fZ_nW_n)\nonumber\\
 &+t_k f\{g(\nabla_{Z^T}W,N)+Z_n\mathcal D(W)
                   +2Z_ng(\nabla_NW,N)-g(Z,\nabla_NW)\}\nonumber\\
 &+\frac{kKf}{d(k+1)(k+2)}
                 \{g(Z,W)-2(k+1)Z_nW_n\},
\end{align}
where $\mathcal D(W)=\sum_{a<n}g(\nabla_{e_a}W,e_a)$ and $Z_n=g(Z,N)$.
\end{lemma}
\begin{proof}
These are the scalar and ordinary-Clifford specializations of the evaluated five-case boundary kernels in Section 6 of Wang's arXiv paper \cite{WangDeRham}. We specify the specialization, since using a curvature-recovery cancellation from that paper would give a different answer. In its third insertion choose the auxiliary hatted product $\hat c(X)\hat c(Y)=\Id$, by setting $X=Y$ a unit vector field. Its $G$ is then identically one. Insert the scalar weight $f$ in the first factor. The normal-derivative case adds $N(f)[u_kg(Z,W)-v_kZ_nW_n]$; every other term is simply multiplied by $f$. This gives \eqref{cliffboundary}. In its fourth insertion choose both even hatted products to be the identity. Its $J=1$ and right-insertion derivative $J_B=0$; the scalar weight contributes precisely $b_kN(f)$, proving \eqref{scalarboundary}.

The reduction is also valid for normalized spin traces. In a local spin realization of the exterior module the extra dual-spin connection occurs once at this symbol order and has zero trace. All surviving ordinary-Clifford traces divided by the module rank therefore agree in the two realizations. No global spin factorization is required for the exterior statement.

For clarity, the contour normalization underlying these coefficients is fixed by retaining the principal part at $z=i$ in $\pi^+_z$, with $q=1+z^2$. The sums in \eqref{ext:bformula} have losses $|\alpha|=1$, $j=1$, $k'=1$, or one subleading symbol. Tangential derivatives of the right principal symbol vanish at the boundary coordinate center. Normal integration uses $2\pi i$ times the upper-pole residue, and tangential averaging uses $\av{\xi_a\xi_b}_{S^{d-1}}=\delta_{ab}/d$. The coefficient of $N(f)$ in the scalar kernel can be checked directly: it equals
\begin{equation}
 \frac12\int_{\mathrm R}\left[
 2kz^2q^{-k-2}+kq^{-k-1}-2k(k+1)z^2q^{-k-2}\right]dz
 =\pi\beta_k\frac{k}{2(k+1)}.
\end{equation}
Here the first two terms arise from differentiating the vector numerator and denominator; equivalently the combined integrand inside the brackets is $kq^{-k-1}-2k^2z^2q^{-k-2}$. To evaluate the real integrals, set
\begin{align*}
 A_k&=\int_{\mathbb R}(1+z^2)^{-k-1}dz
     =\frac{\sqrt\pi\Gamma(k+1/2)}{\Gamma(k+1)}=\pi\beta_k,\\
 B_k&=\int_{\mathbb R}z^2(1+z^2)^{-k-2}dz
     =\frac{\Gamma(3/2)\Gamma(k+1/2)}{\Gamma(k+2)}
      =\frac{A_k}{2(k+1)}.
\end{align*}
For example, substituting $u=z^2$ after using evenness gives respectively the beta integrals $B(1/2,k+1/2)$ and $B(3/2,k+1/2)$. The gamma recurrence and $\Gamma(1/2)=\sqrt\pi$ give the displayed values. Thus the contour coefficient is
\[
 \tfrac12(kA_k-2k^2B_k)
 =\tfrac12 A_k\left(k-\frac{k^2}{k+1}\right)
 =\pi\beta_k\frac{k}{2(k+1)}.
\]
Multiplication by the tangential sphere volume and division by the full sphere volume produces $\kappa_nb_k$. This checks the scalar derivative coefficient; the other coefficients are supplied by the cited evaluated boundary kernels, not by this single scalar integral. This check fixes both the projection sign and the common angular prefactor.
\end{proof}

\begin{theorem}[Final geometric factorized boundary action]\label{finalboundary}
For the factorization above on the warped collar \eqref{warped}, the unperturbed spin Dirac operator satisfies
\begin{equation}\label{fullboundary}
 \mathcal G^{\rm fact}(\phi)
 =\int_M[s(L^2-|H|^2)-Rs^2/4]\dv
 +\int_{\partial M}\left[\mathcal J_0+\kappa_n\mathcal J_k\right]dS,
\end{equation}
where every quantity is geometric and
\begin{equation}\label{Jzero}
 \mathcal J_0=-2pH(v,v)+spL-sH(N,v),
\end{equation}
\begin{align}\label{Jk}
 \mathcal J_k={}&\frac{3(k-2)}{(k+1)(k+2)}s s_N
 +\frac{6k}{(k+1)(k+2)}p^2s_N
 +\frac{12k}{(k+1)(k+2)}spH_{NN}\nonumber\\
 &-\frac3{k+1}spL
 -\frac{6kK}{d(k+1)(k+2)}s\{s-2(k+1)p^2\}.
\end{align}
The same normalized result holds for the full de Rham operator. The theorem does not impose parallel scalar jets or a product collar.
\end{theorem}
\begin{proof}
The principal symbol of $P$ is $-8i c(v\wedge\nabla_vv)\langle v,\xi\rangle$, whose trace is zero. Since the first boundary pair has zero loss and the right principal symbol is scalar, its Green residue vanishes pointwise.

More explicitly, $\sigma_{-1}(PD^{-2})=-8i c(v\wedge w)\langle v,\xi\rangle|\xi|^{-2}$, while $\sigma_{2-n}(D^{-n+2})=|\xi|^{2-n}\Id$. Projection in $\xi_n$ and the normal-covariable derivative affect only scalar factors. The fiber trace still contains $c(v\wedge w)$ and is zero. This zero-loss argument does not apply to the other pairs, whose subleading symbols and derivative terms must be retained.

For the second pair use the exact differential identity
\begin{equation}
 AB=A\{D,A\}=ADA-sD,\qquad
 U_2=sADA D^{-2}-s^2D^{-1}.
\end{equation}
For $Z=W=v$, $f=s$, the braces in the second line of \eqref{cliffboundary} reduce to $pL$. Indeed
\begin{equation}
 g(\nabla_{v^T}v,N)=H(N,v)-pH_{NN},\qquad
 \mathcal D(v)=L-H_{NN},
\end{equation}
and $g(v,\nabla_Nv)=H(N,v)$. Consequently the entire bracket is
\[
 \big(H(N,v)-pH_{NN}\big)+p(L-H_{NN})
       +2pH_{NN}-H(N,v)=pL.
\]
The other two derivatives in the kernel are
\[
 N(fg(v,v))=N(s^2)=2ss_N,
 \qquad N(fp^2)=N(sp^2)=p^2s_N+2spH_{NN}.
\]
Substituting these expressions, with $f=s$, gives the Clifford kernel in units of $\kappa_n$:
\begin{equation}
 S_c=2u_kss_N-v_k(p^2s_N+2spH_{NN})+t_kspL
 +\frac{kK}{d(k+1)(k+2)}s(s-2(k+1)p^2).
\end{equation}
The second and third pair contributions are $\kappa_n(S_c-2b_kss_N)$ and $2\kappa_nb_kss_N$, respectively.

Here the negative scalar term in $U_2$ gives $-b_kN(s^2)$, whereas $U_3$ gives $+b_kN(s^2)$. Their weights in the completed functional are different, so these contributions must be combined only after multiplication by those weights. Multiply by their defining coefficients $-6$ and $-6/(n-2)$, with $n-2=2k$. Their sum is
\begin{equation}
 \kappa_n\{-6S_c+12(1-1/(2k))b_kss_N\}.
\end{equation}
Substitution of $b_k,t_k,u_k,v_k$ gives \eqref{Jk}:

the $p^2s_N$, $spH_{NN}$, and $spL$ coefficients are respectively $6v_k$, $12v_k$, and $-6t_k$, while the $K$ coefficient is $-6k/[d(k+1)(k+2)]$. In particular the coefficient of $ss_N$ is
\begin{equation}
 -12u_k+12(1-1/(2k))b_k
       =\frac{3(k-2)}{(k+1)(k+2)}.
\end{equation}
The remaining term $\mathcal J_0$ is exactly the pure-truncation Stokes term \eqref{ext:pure}, rewritten with $\nu=-N$. This proves \eqref{fullboundary}.
\end{proof}

\begin{corollary}[Dimension six]
For $n=6$, $k=2$ and $\kappa_6=1$. The complete boundary density is
\begin{equation}\boxed{
 \mathcal J^{(6)}=(2p^2-s)H(N,v)+2spH_{NN}-2pH(v,v)
                  -\frac K5s(s-6p^2).}
\end{equation}
Thus \eqref{fullboundary} in dimension six contains this expression in place of $\mathcal J_0+\kappa_n\mathcal J_k$.
\end{corollary}
\begin{proof}
Here $\beta_2=\binom42/16=3/8$, $\operatorname{vol}(S^4)=8\pi^2/3$, and $\operatorname{vol}(S^5)=\pi^3$, so $\kappa_6=1$. At $k=2$ the coefficient of $ss_N$ vanishes, and \eqref{Jk} becomes
\[
 \mathcal J_2=p^2s_N+2spH_{NN}-spL-\tfrac K5s(s-6p^2).
\]
Adding $\mathcal J_0=-2pH(v,v)+spL-sH(N,v)$ cancels $spL$. Replacing $s_N$ by $2H(N,v)$ gives the displayed density.
\end{proof}

\subsection{Geometric checks and range of the boundary theorem}
For $n=4$, $\kappa_4=1$, and direct substitution gives
\begin{equation}
 \mathcal J_1=-\tfrac12ss_N+p^2s_N+2spH_{NN}
                  -\tfrac32spL-\tfrac13Ks(s-4p^2).
\end{equation}
On a product collar $K=0$, all extrinsic-curvature terms disappear but the scalar jet terms remain. At a boundary point with $H=0$, the six-dimensional correction is $-Ks(s-6p^2)/5$, which need not vanish on a non-product collar. If $d\phi=0$ on the boundary, every displayed term vanishes. For a purely normal gradient $v=pN$ in dimension six, the formula reduces to $p^3H_{NN}+Kp^4$.

Indeed $s=p^2$, $H(N,v)=pH_{NN}$, and $H(v,v)=p^2H_{NN}$, so the three Hessian terms sum to $(1+2-2)p^3H_{NN}$. The curvature term is $-(K/5)p^2(p^2-6p^2)=Kp^4$. On a product collar the latter disappears, leaving the normal Hessian contribution. These substitutions use only boundary values of $v$ and $H$ and do not assume that the scalar is constant in a neighborhood. These checks distinguish the final result from the incorrect assertion that all Green terms vanish.

The formulas provide a fully contracted result for the fixed truncation product and the warped metric class specified in \eqref{warped}. They are not asserted for a general non-umbilic collar, nor for arbitrary $D+\psi$ at the boundary. The latter has additional subleading symbols and requires an additional boundary theorem. The perturbation results of the preceding sections concern closed manifolds. Finally, none of the boundary residues is identified here with the variational boundary terms of \cite{Padilla}; that identification would require a separate analysis of boundary data and metric variations.

\section{Conclusions}
The single-scalar specialization of ordered commutator residues provides a direct route from Dirac operator algebra to several scalar derivative actions. The crucial order reduction makes the quartic calculation short enough to expose its geometric content: the original four-word functional produces a Ricci correction, and the completed three-residue combination produces the covariant quartic Galileon. This distinction survives the transition from flat to curved geometry and is visible in the explicit sphere example.

The extension to admissible spectral triples requires ordering and analytic assumptions. Under those assumptions the same definition can be evaluated in several geometries. The one-form invariance, three-form correction, twisted-spin and de Rham equalities, equal-scalar two-sheet term, and noncommutative-torus polynomial show both the scope and the limitations of the construction. They do not amount to a classification of all scalar spectral actions.

The boundary calculation closes the previously unevaluated part for the specified unperturbed warped-collar problem. Its final expression separates the Stokes term from the singular Green residue and displays their nontrivial cancellation in dimension six. The result depends on the chosen factorization; preserving that choice is as important as preserving the Clifford and curvature conventions. General non-umbilic collars, perturbed boundary operators, and independently varying sheet scalars remain distinct extensions rather than implicit claims of the present theorems.
\section*{Acknowledgements}
\addcontentsline{toc}{section}{Acknowledgements}
The author was supported by Science and Technology Development Plan Project of Jilin Province, China: No. 20260102245JC and NSFC No. 11771070.
\section*{Data Availability}
\addcontentsline{toc}{section}{Data Availability}
Data sharing is not applicable to this article as no new data were created or analyzed in this study.
\section*{Declarations}
\addcontentsline{toc}{section}{Declarations}
\noindent\textbf{Conflict of interest} The authors have no conflict of interest to declare that are relevant to the content of this article.


\addcontentsline{toc}{section}{References}
\begin{thebibliography}{99}
\bibitem{Ackermann} T. Ackermann, \emph{A note on the Wodzicki residue}, Journal of Geometry and Physics 20 (1996), 404--406.
\bibitem{BDSZ} A. Bochniak, L. D\k{a}browski, A. Sitarz and P. Zalecki, \emph{On geometric spectral functionals}, SIGMA \textbf{22} (2026), 035, \href{https://doi.org/10.3842/SIGMA.2026.035}{doi:10.3842/SIGMA.2026.035}.
\bibitem{DSZ} L. D\k{a}browski, A. Sitarz and P. Zalecki, \emph{Spectral metric and Einstein functionals}, Advances in Mathematics \textbf{427} (2023), 109128, \href{https://doi.org/10.1016/j.aim.2023.109128}{doi:10.1016/j.aim.2023.109128}.
\bibitem{Hodge} L. D\k{a}browski, A. Sitarz and P. Zalecki, \emph{Spectral metric and Einstein functionals for the Hodge--Dirac operator}, Journal of Noncommutative Geometry 19 (2025), 1089--1102, arXiv:2307.14877.
\bibitem{SpectralTorsion} L. D\k{a}browski, A. Sitarz and P. Zalecki, \emph{Spectral torsion}, Communications in Mathematical Physics 405 (2024), 130, doi:10.1007/s00220-024-04950-7.
\bibitem{DEV} C. Deffayet, G. Esposito-Far\`ese and A. Vikman, \emph{Covariant Galileon}, Physical Review D \textbf{79} (2009), 084003, \href{https://doi.org/10.1103/PhysRevD.79.084003}{doi:10.1103/PhysRevD.79.084003}.
\bibitem{Generalized} C. Deffayet, X. Gao, D. A. Steer and G. Zahariade, \emph{From k-essence to generalised Galileons}, Physical Review D 84 (2011), 064039, arXiv:1103.3260.
\bibitem{FGLS} B. V. Fedosov, F. Golse, E. Leichtnam and E. Schrohe, \emph{The noncommutative residue for manifolds with boundary}, Journal of Functional Analysis 142 (1996), 1--31.
\bibitem{HaLeePonge} H. Ha, G. Lee and R. Ponge, \emph{Pseudodifferential calculus on noncommutative tori, II. Main properties}, arXiv:1803.03580.
\bibitem{KalauWalze} W. Kalau and M. Walze, \emph{Gravity, non-commutative geometry and the Wodzicki residue}, Journal of Geometry and Physics 16 (1995), 327--344.
\bibitem{Kastler} D. Kastler, \emph{The Dirac operator and gravitation}, Communications in Mathematical Physics 166 (1995), 633--643.
\bibitem{Kobayashi} T. Kobayashi, \emph{Horndeski theory and beyond: a review}, Reports on Progress in Physics 82 (2019), 086901, arXiv:1901.07183.
\bibitem{NRT} A. Nicolis, R. Rattazzi and E. Trincherini, \emph{The Galileon as a local modification of gravity}, Physical Review D \textbf{79} (2009), 064036, arXiv:0811.2197.
\bibitem{Padilla} A. Padilla and V. Sivanesan, \emph{Boundary terms and junction conditions for generalized scalar-tensor theories}, Journal of High Energy Physics 08 (2012), 122, arXiv:1206.1258.
\bibitem{Ponge} R. Ponge, \emph{Noncommutative residue and canonical trace on noncommutative tori. Uniqueness results}, SIGMA 16 (2020), 061, doi:10.3842/SIGMA.2020.061.
\bibitem{Lovelock} K. Van Acoleyen and J. Van Doorsselaere, \emph{Galileons from Lovelock actions}, Physical Review D 83 (2011), 084025, arXiv:1102.0487.
\bibitem{Vassilevich} D. V. Vassilevich, \emph{Heat kernel expansion: user's manual}, Physics Reports 388 (2003), 279--360, arXiv:hep-th/0306138.
\bibitem{WWBoundary} J. Wang and Y. Wang, \emph{The Dabrowski--Sitarz--Zalecki type theorems for six dimensional manifolds with boundary}, Journal of Mathematical Physics 64 (2023), 122501, doi:10.1063/5.0165903.
\bibitem{WangBoundary} Y. Wang, \emph{Gravity and the noncommutative residue for manifolds with boundary}, Letters in Mathematical Physics 80 (2007), 37--56.
\bibitem{WW} T. Wu and Y. Wang, \emph{The Connes--Chamseddine Cycle and the Noncommutative Integral}, Complex Analysis and Operator Theory \textbf{19} (2025), article 27.
\bibitem{WangClifford} Y. Wang, \emph{Clifford-weighted residues, partial spectral curvature, and torsion}, arXiv:2610.34256v1 [math.DG] (2026), \url{https://arxiv.org/abs/2610.34256}.
\bibitem{WangDeRham} Y. Wang, \emph{Riemannian Curvature Functionals for de Rham Spectral Triples}, arXiv:2611.27776v1 [math.DG] (2026), \url{https://arxiv.org/abs/2611.27776}.
\end{thebibliography}
\end{document}